\documentclass[11pt]{amsart}
\usepackage[utf8]{inputenc}
\usepackage[T1]{fontenc}
\usepackage{lmodern}
\usepackage{amsmath,amssymb,amsthm}
\usepackage{enumitem}
\usepackage[a4paper,margin=1.1in]{geometry}
\usepackage[hidelinks]{hyperref}

\theoremstyle{plain}
\newtheorem{theorem}{Theorem}[section]
\newtheorem{lemma}[theorem]{Lemma}
\newtheorem{proposition}[theorem]{Proposition}
\newtheorem{corollary}[theorem]{Corollary}

\setlist{nosep,leftmargin=2.4em}

\newcommand{\K}{\mathcal{K}}
\newcommand{\hole}{\ast}
\newcommand{\Sat}{\mathrm{Sat}}
\newcommand{\emb}{\preceq}
\newcommand{\cl}{\mathrm{cl}}
\newcommand{\bdia}{\blacklozenge}
\newcommand{\ebar}{\bar{e}}
\newcommand{\Trans}{\mathrm{Trans}}
\newcommand{\wTrans}{\mathrm{wTrans}}

\begin{document}

\title{Finite model property for path-shortening modal reduction principles}
\author{Per Magnus Jiewertz}
\email{jiewertz@gmail.com}
\date{13 December 2026}
\begin{abstract}
Every normal modal logic obtained by adding to $\mathbf K$ any set of axioms
of the form $\Box^m p\to\Box^n p$, with $0<m<n$, has the finite model property.
Each is axiomatized by a finite subset of the given axioms and, by the
finite model property, is decidable.
Together with earlier results of Gabbay and Knudstorp, this settles
Segerberg's single-axiom question and gives decidability of
$\mathbf K\oplus(\Box^m p\to\Box^n p)$ for all $m,n\ge0$.
We also consider axioms requiring each path of length $a+kg$ to admit a
shortcut with the same endpoints and length in $\{a,a+g,\ldots,a+(k-1)g\}$,
where $a,g,k\ge1$. If the step sizes in a family of such axioms have a
common positive multiple, its logic is finitely axiomatizable, has the
finite model property and is decidable. This includes positive-length
$m$-transitivity.
Both applications follow from a finite model criterion for path conditions.
After saturation, Kruskal's tree theorem yields only finitely many distinct
sets of trees rejected by contexts. These sets generate the distributive
lattice from which we construct the finite frame.
Under the author's direction,
AI agents found the proof and formalised the frame theorems in Lean~4.
\end{abstract}
\maketitle

\section{Introduction}

In their 1997 book \emph{Modal Logic}, Chagrov and Zakharyaschev~\cite{CZ}
record a question of Segerberg (Problem~11.2). Does every logic obtained by
adding a single axiom $\Box^m p\to\Box^n p$ to $\mathbf K$ have the finite
model property? Gabbay~\cite{Ga} had settled the cases in which one exponent
is $1$. For distinct exponents greater than $1$, Knudstorp~\cite{Kn} proved
the result when $m>n$. We treat the other direction. When $0<m<n$, the
axiom requires every path of length $n$ to admit a path of length $m$ with
the same endpoints. Lin and Ma~\cite{LM} proposed a proof for the
quasi-transitive logic $\mathbf K\oplus(\Box^2p\to\Box^3p)$. Knudstorp
subsequently listed this case as open~\cite[\S1]{Kn}. Dvorkin~\cite[p.~778]{Dv}
listed the finite model property of $\mathbf K\oplus(\Box^m p\to\Box^n p)$
as open for all $n>m\ge2$.

Together with the earlier results, our shortening theorem settles the
single-axiom question for all exponents (Corollary~\ref{cor:single}).
Chagrov and Zakharyaschev also ask whether extensions of
$\mathbf K$ axiomatized by modal reduction principles are finitely
approximable and decidable~\cite[Problem~11.3]{CZ}. Both properties hold
for extensions of $\mathbf{K4}$ axiomatized by such
principles~\cite[Theorem~11.49]{CZ}. Over $\mathbf K$, Theorem~\ref{thm:sets} and
Proposition~\ref{prop:basis} answer Problem~11.3 affirmatively for any set
of axioms $\Box^m p\to\Box^n p$ with $0<m<n$, including infinite sets.

Dvorkin~\cite{Dv} also lists as open the finite model property for the least $m$-transitive logic
and its weak variant, for $m\ge2$. In the first, every path of length $m+1$
must admit a shorter path of positive length with the same endpoints. The
weak variant also permits length zero. Dvorkin proves the finite model
property for stronger logics~\cite[Corollary~3.5]{Dv}.
Theorem~\ref{thm:prog} allows any family in which the
permitted shortcut lengths form an arithmetic progression whose next term
is the premise length, provided the step sizes have a common positive
multiple. Taking the permitted lengths to be $1,\ldots,m$ settles the
positive-length question (Corollary~\ref{thm:mtrans}).

Both applications follow from the finite model criterion
(Theorem~\ref{thm:criterion}). It has two hypotheses. First, the path
conditions are stable modulo a common period $D\ge1$. This means that on
frames satisfying the conditions, increasing any positive premise length by
a multiple of $D$ preserves the required conclusion. Second, every permitted
shortcut to the prescribed endpoint must have positive length.

In a filtration, consecutive edges of a quotient path may be witnessed by
different representatives of their common vertex. The original path condition
then gives no direct way to find a shortcut between the quotient endpoints.
We obtain finiteness by comparing trees that describe what can be realised
together at a world, and recover the shortcuts from inequalities in a
finite distributive lattice.

Start with a model of a formula $\varphi$. Whenever a path of length $1+tD$
leads from $w$ to $v$, add the edge $wRv$ if $v$ satisfies $\psi$ for every
boxed subformula $\Box\psi$ of $\varphi$ true at $w$. These edges preserve
the truth of the subformulas, and the period ensures that the enlarged frame
still satisfies the path conditions.

We describe requirements on a world by a finite rooted tree. Its nodes
specify subformulas that must be true or false, and each child requires a
successor realising its subtree. To compare two trees, we allow an edge of
the smaller tree to span a path of length $1+tD$ in the larger tree if the
endpoint labels guarantee an edge in the enlarged model. A world realising
the larger tree then realises the smaller one. In any realisation we can
record at each node the truth value of every subformula at its witnessing
world. On each parent--child edge these labels show, for every relevant
box, that the box is false at the parent or its body is true at the child.
Kruskal's theorem gives a well-quasi-order on trees with this property.
For each tree with one place left blank (a context), consider the set of
fillings that make the whole tree unrealisable. Section~\ref{sec:contexts}
uses the well-quasi-order to show that only finitely many such sets occur.

These rejection sets determine a finite lattice whose nonzero join-prime elements are
the worlds of the new frame. The construction depends on $\varphi$, so we
must show that every frame it produces satisfies the original conditions.
Write $\bdia$ for the diamond operation on the lattice. By definition there
is an edge from $z$ to $y$ when $z\le\bdia y$.
Lemma~\ref{lem:transfer} turns each path condition into a lattice
inequality. Given a premise path from $x$ to $y$, the inequality either
supplies a path whose endpoint is unrestricted or gives $x\le\bdia^i y$
for a permitted length $i$. For $i\ge1$ we can
follow $i-1$ edges to a world $z\le\bdia y$ and take the last edge to $y$
itself. At length zero we would have only $x\le y$, which allows distinct
worlds. This is where the positive-length hypothesis enters.

\section{The finite model criterion and saturation}\label{sec:saturation}

A path of length $k$ is a sequence of worlds $w_0,\ldots,w_k$ with
$w_i R w_{i+1}$ for $i<k$. Worlds may repeat. We write $R^k$ for the
relation between the endpoints of such paths, so $R^0$ is equality.
A class of frames has the \emph{finite model property} (FMP) if every modal
formula satisfiable on one of its frames is satisfiable on a finite frame in the class.

Formulas are built from variables, $\bot$, $\to$ and $\Box$. We write $\neg\psi$
for $\psi\to\bot$ and $\Diamond\psi$ for $\neg\Box\neg\psi$. Subformulas are
taken after expanding abbreviations.

A path condition
$(n,I,J)$, with $I,J$ finite sets of natural numbers, requires that
\[
 wR^n v\quad\Longrightarrow\quad
 (\exists i\in I\ \ wR^i v)\ \lor\ (\exists j\in J\ \exists z\ \ wR^j z).
\]
A set of conditions is \emph{stable modulo $D$} if, on every frame satisfying the set,
the same conclusions hold with $n+tD$ in place of each positive $n$, for all $t\ge0$.
A zero-length premise is tested only at length zero.

\begin{theorem}[Finite model criterion]\label{thm:criterion}
A set of path conditions stable modulo some $D\ge1$, with $0\notin I$ for every
condition, defines a class with the FMP.
\end{theorem}

The proof starts by enlarging a model while preserving the truth of the
subformulas of interest. Sections~\ref{sec:trees} and~\ref{sec:contexts}
establish finite context index. Section~\ref{sec:finite} constructs the
finite model and completes the proof.

\paragraph{Saturation.}
Fix a formula $\varphi$ and its finite set $S$ of subformulas. Call $v$
\emph{compatible} with $w$ if, for every $\Box\psi\in S$ true at $w$, the formula $\psi$
is true at $v$. With a positive integer $D$ as period, define the \emph{saturation}
$M^\sigma$ of $M=(W,R,V)$ by keeping its worlds and valuation and putting
\[
  wR^\sigma v \quad\Longleftrightarrow\quad
  v\text{ is compatible with }w
  \ \text{ and }\ wR^{1+tD}v\text{ for some }t\ge0 .
\]
Every original edge survives. Compatibility preserves every true box in $S$,
and an original successor still witnesses every false box. Induction therefore gives
$M,w\models\psi$ iff $M^\sigma,w\models\psi$ for $\psi\in S$. Moreover an $l$-edge path
in $M^\sigma$ expands into a path of length $l+tD$ in $M$. In particular,
a path of length $1+sD$ expands to one of length $1+(s+t)D$.
Preservation of subformula truth also preserves the compatibility test at
its endpoints. Thus every edge admitted by a second saturation was already
admitted by the first.

To check closure of the class under saturation, expand a saturated premise
path in the original model and apply stability. Each resulting witness path
uses original edges and thus survives saturation. For $n=0$ the premise is
equality in either model and the original condition supplies the witness
directly. The restriction on $I$ enters at the last edge of the finite-frame proof.

\section{Embeddings of modal trees}\label{sec:trees}

A \emph{positive tree} describes a world by signed literals $\psi^+,\psi^-$
($\psi\in S$), conjunction and diamond. A world realises $\psi^+$ when it satisfies $\psi$ and $\psi^-$ when it falsifies $\psi$. Conjunction combines requirements at the
same node. Each diamond introduces a child. Two children can be witnessed by the same
world. We also allow a distinguished literal $\hole$, false at every world, to mark
sites of substitution below. Equivalently a tree term is a literal, $X\wedge Y$,
or $\Diamond X$. The root of a conjunction carries the union of the two sets of
root literals and the concatenation of the two child lists. A diamond has no root
literals and one child. Write $\lambda(a)$ for the root literals of a tree $a$. Two nodes $a,b$ \emph{force compatibility} when
\[
   \text{for every }\Box\psi\in S,\qquad
   (\Box\psi)^-\in\lambda(a)\quad\text{or}\quad\psi^+\in\lambda(b).
\]
In any realisation of these labels, the corresponding worlds are compatible.

Write $X\emb Y$ if $\lambda(X)\subseteq\lambda(Y)$
and each child of $X$ embeds recursively at a child of $Y$ or at a descendant
reached by a path of length $1+tD$ whose endpoints force compatibility ($t\ge0$). This relation allows different children
to match the same child.

\begin{lemma}\label{lem:pre}
The relation $\emb$ is a preorder on all trees, including trees with partial labels.
\end{lemma}
\begin{proof}
Reflexivity uses the actual child edge at every node. For transitivity choose the
node maps witnessing $X\emb Y$ and $Y\emb Z$ by making the recursive choices at
each child occurrence. Root literals are included along their composite. Consider
one edge $a\to b$ of $X$. If its first image is an edge of $Y$, its second image
is an allowed step by the definition of $Y\emb Z$. Otherwise its first image is
a path of length $1+tD$ whose endpoints force compatibility. Each edge on this
path maps into $Z$ as a path of length $1+sD$ for some $s\ge0$. Concatenating gives
a nonempty path of length $1$ modulo $D$. For each box, the certifying literal at
one of the two endpoints in $Y$ survives at its image in $Z$. Thus the composite
uses an allowed step in this case too. Making this choice at every edge gives
$X\emb Z$.
\end{proof}

\paragraph{Soundness.}
If a world realises $Y$ in a saturated model and $X\emb Y$, it realises $X$.
Induct from the leaves. An actual child gives a successor immediately. For
a stretched edge the larger tree supplies a path to the required witness.
The endpoint literals certify compatibility, and saturation supplies a single
edge to that witness. Every realised tree remains realised on saturating its model.
Consequently the trees satisfiable in a class closed under saturation form a
downward closed language for $\emb$.

\paragraph{Completion.}
The relation $\emb$ need not be a well-quasi-order on trees with partial
labels. If $p,\Box p\in S$, the trees $\Diamond^k p^-$, $k\ge1$, are
pairwise incomparable because their labels cannot certify a stretched edge.
Given a realised tree, choose worlds witnessing its diamonds and add
the full signed $S$-type of the chosen world at every node. The old tree embeds in the enlargement by the identity on node occurrences,
and the same assignment realises both. On each edge $a\to b$, either the source falsifies
$\Box\psi$ or the target satisfies $\psi$. Thus every parent--child pair forces
compatibility. Call a tree with this last property \emph{locally compatible}.

\begin{lemma}[Embedding of locally compatible trees]\label{lem:key}
Let $X$ be locally compatible. Suppose a map from the nodes of $X$ to those of $Y$
takes root to root and proper descendants to proper descendants, preserves depth
modulo $D$, and carries every literal at each node to its image. Then $X\emb Y$.
\end{lemma}
\begin{proof}
Consider an edge $a\to b$ of $X$. Its images are joined by a nonempty path whose
length is $1$ modulo $D$. For each box in $S$, the negative box literal at $a$ or
the positive body literal at $b$ survives at its image. Hence the image pair forces
compatibility. Induction from the leaves supplies the required recursive embeddings.
\end{proof}

\begin{theorem}[Kruskal~\cite{Kr,NW}]\label{thm:kruskal}
Let $T_0,T_1,\ldots$ be finite rooted trees with nodes labelled from a finite set.
Then for some $i<j$ there is an injective map from the nodes of $T_i$ to the nodes of
$T_j$ that preserves labels and greatest lower bounds, and hence proper descendants.
\end{theorem}

Label each node by its set of literals, its depth modulo $D$, and a bit marking
the root. The alphabet is finite. Given an infinite sequence of locally compatible
trees, Theorem~\ref{thm:kruskal} supplies such a map from an earlier tree to a later
one. The root marker ensures that the map sends root to root.
Lemma~\ref{lem:key} then gives the modal embedding. So
$\emb$ is a well-quasi-order on locally compatible trees.

\section{Recognisability by contexts}\label{sec:contexts}

Fix a class $\K$ of models closed under saturation at the chosen period, and write
$\Sat$ for the trees realised at some world in some model of $\K$. A one-hole
context $u$ is generated from a blank by $u\mapsto u\wedge Z$ and
$u\mapsto\Diamond u$, with $Z$ any fixed tree. Write $u[X]$ for the result of
substituting $X$ for the blank in $u$, and $N_u=\{X:u[X]\notin\Sat\}$ for
the rejection set of $u$.
One-hole contexts are closed under composition, by induction on the construction
of the outer context.
A realisation of $u[X]$ at $w$ singles out a world $v$ realising $X$ such that
every $Y$ realised at $v$ can replace $X$ in that same realisation at $w$.
Indeed a conjunction keeps the witness for its side branch, and a diamond
keeps its chosen successor. We use this substitution at a fixed world again in
Section~\ref{sec:finite}.

There is also a substitution on arbitrary marked trees. Write $c\langle X\rangle$
for the tree obtained by replacing every occurrence of $\hole$ in $c$ with $X$.
In the rooted-tree picture each marked node acquires the root literals and
children of $X$ at that node. We allow zero or several marks here, even though
the context $u$ has only one blank.

\begin{lemma}[Substitution]\label{lem:sub}
If $c\emb d$ and $X\emb Y$, then $c\langle X\rangle\emb d\langle Y\rangle$.
\end{lemma}
\begin{proof}
Follow the map witnessing $c\emb d$ on the old nodes. Every ordinary literal
survives substitution, and an image of a marked node is marked. Substitution
preserves the edges between old nodes in both trees. Thus an edge mapped to
a single edge still has that image, and a stretched edge still maps to the
same path. Its endpoint certificates survive because they are signed
formula literals. At each marked node extend this map over each copy
of $X$ by the embedding into a copy
of $Y$ at the image. Their roots are already identified with the respective
marked nodes, so the two maps agree there. Extra marks in $d$ only add
requirements at the target. These choices satisfy the recursive definition.
\end{proof}

First restrict the fillings and the marked trees to the set $\mathcal A$ of locally
compatible trees. For $c\in\mathcal A$ put $P_c=\{Y\in\mathcal A:c\langle Y\rangle\notin\Sat\}$.
The next argument applies to both copies of $\mathcal A$. The substituted result may be
any tree.

\begin{lemma}[Myhill--Nerode form; for words see~\cite{EHR}]\label{lem:MN}
Let fillings and contexts each be well-quasi-ordered by $\emb$, with
$u[X]\emb u'[X']$ whenever $u\emb u'$ and $X\emb X'$, and let the realisable trees be
downward closed under $\emb$. Then the rejection sets $N_u$, restricted to the given
fillings, take only finitely many values.
\end{lemma}
\begin{proof}
Let $C$ and $F$ be the given sets of contexts and fillings. By monotonicity
of substitution and downward closure of $\Sat$, the rejection relation
$U=\{(u,X)\in C\times F:u[X]\notin\Sat\}$ is upward closed in the product
order. The product of two well-quasi-orders is well-quasi-ordered, so $U$
has a finite basis $(u_i,X_i)$, $1\le i\le k$. Taking the section at $u$ gives
\[
 N_u=\bigcup_{i:\,u_i\emb u}\uparrow X_i,
 \qquad \uparrow X_i=\{Y\in F:X_i\emb Y\}.
\]
Hence at most $2^k$ distinct rejection sets occur.
\end{proof}

By Lemma~\ref{lem:sub}, soundness and the well-quasi-order on $\mathcal A$, the family
of sets $P_c$ is finite. We now recover the tests $N_u$ on \emph{all} trees.
Say that $c\in\mathcal A$ lies above $u$ if $u[X']\emb c\langle Y'\rangle$ whenever
$X'\emb Y'$.

For example, take $u[\cdot]=\Diamond(\cdot\wedge p^+)$ with $p\in S$.
Suppose $w$ realises $u[X]$ via a successor $v$ realising $X\wedge p^+$.
Form a two-node tree $c$ by labelling the root and child with the full
signed types of $w$ and $v$, respectively, and marking the child.
Since $wRv$, the two labels force compatibility. The child's label contains
$p^+$, so any embedding $X'\emb Y'$ extends along the root edge to give
$u[X']\emb c\langle Y'\rangle$. Thus $c$ lies above $u$. For every $Y$
realised at $v$, the same edge $wRv$ witnesses $c\langle Y\rangle$ at $w$
after substitution at the marked child.

\begin{lemma}[Completion at the hole]\label{lem:complete}
If $u[X]$ is realised at $w$ in $M$, there are a marked tree $c\in\mathcal A$ above
$u$ and a world $v$ realising $X$ such that $M,w$ realises $c\langle Y\rangle$
for every $Y$ realised at $v$. The root of $c$ carries the full signed type of $w$.
\end{lemma}
\begin{proof}
Choose the witnesses of $u[X]$ and induct on $u$. At the blank take $v=w$ and
label the marked root by $\hole$ and the signed type of $w$. After substitution,
any filler embeds in its enlargement by this type, and any filler realised at
$w$ is still realised there together with every added literal.
At $u_1\wedge Z$, use the marked tree for $u_1$ at $w$ and conjoin a completion
of $Z$ at $w$, typing each of its nodes by its chosen witness. A realised side
branch has no hole, so subsequent substitutions leave it fixed. The two
embeddings extend over the conjunction, and the same $v$ works.
At $\Diamond u_1$, take the inductive completion at the chosen successor $w'$.
Adjoin a parent carrying the type of $w$. Its edge forces compatibility because
$wRw'$ and the two types are complete. The actual child edge lifts the inductive
embedding under a diamond. Keeping $w'$ as witness proves the substitution
assertion for every $Y$ realised at $v$.
\end{proof}

\begin{theorem}[Finite context index]\label{thm:index}
Only finitely many distinct rejection sets $N_u$ occur.
\end{theorem}
\begin{proof}
For any tree $X$ we have
\[
 u[X]\in\Sat\quad\Longleftrightarrow\quad
 \exists c\in\mathcal A\text{ above }u\ \exists Y\in\mathcal A\;
       (X\emb Y\ \land\ Y\notin P_c).
\]
From right to left use the definition of lying above $u$ and downward closure of
$\Sat$. Conversely, choose a realisation of $u[X]$ at $w$. Take $c,v$ from
Lemma~\ref{lem:complete} and complete $X$ using witnesses starting at this
particular $v$. The resulting $Y\in\mathcal A$ is realised at $v$ and $X\emb Y$, so
$c\langle Y\rangle$ is realised at $w$. Thus $N_u$ is determined by the
subfamily $\{P_c:c\text{ above }u\}$ of a fixed finite family. There are only
finitely many such subfamilies.
\end{proof}

\section{Extraction of a finite frame}\label{sec:finite}

Theorem~\ref{thm:index} gives finitely many distinct tests for satisfiability
in a context. Intersections of their rejection sets form a finite lattice
from which we construct a frame satisfying the original path conditions.

Let $\K$ be the class of models on frames satisfying the conditions of
Theorem~\ref{thm:criterion}. Fix a formula $\varphi$ realised in $\K$ and
take $S$ to be its nonempty set of subformulas. By stability $\K$ is closed
under the saturation of Section~\ref{sec:saturation}. For any set of trees $E$ put
\[
  \cl(E)=\bigcap\{N_u:E\subseteq N_u\}.
\]
The closed sets $B=\cl(B)$ form a finite lattice $L$ by
Theorem~\ref{thm:index}: each is an intersection of a subfamily of the finitely
many rejection sets. Its order is inclusion, meet is intersection, join is
$B\vee C=\cl(B\cup C)$, and $1$ is the set of all trees. Its bottom $0$ consists
of the unrealisable trees. Indeed, the empty context accepts each realisable
tree, and a realisation in any context would provide a realisation of its filler.
A useful consequence of substitution at the world witnessing the hole is that
each closed set is closed under strengthening. If $X$ entails $Y$ at every
world in $\K$ and $Y\in B$, any context accepting $X$ also accepts $Y$.
Taking the contrapositive for each rejection set containing $B$ gives $X\in B$.

\begin{lemma}
$L$ is distributive.
\end{lemma}
\begin{proof}
Let $X\in(A\vee B)\cap C$. To show $X\in(A\cap C)\vee(B\cap C)$,
take any $N_u$ containing both $A\cap C$ and $B\cap C$. For every $Y\in A$,
strengthening gives $Y\wedge X\in A\cap C$, and likewise $Y\wedge X\in B\cap C$
for $Y\in B$. Thus the context $u'=u[\,\cdot\wedge X]$ rejects all of $A\cup B$.
Since $X\in A\vee B$, it too is rejected by $u'$. Hence $u$ rejects $X\wedge X$,
and therefore $X$. This proves the required inclusion. The reverse inclusion
holds in every lattice.
\end{proof}

\begin{lemma}[The diamond operator and its iterates]\label{lem:adj}
For closed sets $A,B$ define
\[
 \bdia A=\cl\{\Diamond X:X\in A\},\qquad H(B)=\{X:\Diamond X\in B\}.
\]
Then $H(B)$ is closed and $\bdia A\subseteq B$ iff $A\subseteq H(B)$.
In particular $\bdia$ preserves $0$ and finite joins. For every $k\ge0$,
\begin{equation}\label{eq:iter}
  \bdia^k A\subseteq B\quad\Longleftrightarrow\quad
       \forall X\in A\quad \Diamond^k X\in B .
\end{equation}
\end{lemma}
\begin{proof}
For a rejection set $N_u$ we have $H(N_u)=N_{u[\Diamond\,\cdot\,]}$.
Taking inverse images commutes with intersections, so $H(B)$ is closed.
By the definition of closure, $\bdia A\subseteq B$ iff $B$ contains
$\Diamond X$ for each $X\in A$. This is precisely $A\subseteq H(B)$.
A left adjoint preserves joins, including the empty join. For~\eqref{eq:iter},
the case $k=0$ is inclusion. For the induction step, $\bdia^{k+1} A\subseteq B$
iff $\bdia^k A\subseteq H(B)$. By induction the latter says
$\Diamond^k X\in H(B)$ for all $X\in A$, which is the right side for $k+1$.
\end{proof}

For $\psi\in S$, let $e(\psi)$ be the set of trees entailing $\psi^+$ throughout
$\K$, and let $\ebar(\psi)$ be the set entailing $\psi^-$. They are the rejection
sets for the respective contexts $(\,\cdot\wedge\psi^-)$ and
$(\,\cdot\wedge\psi^+)$. Equivalently they are the closures of the singleton
signed literals, by closure under strengthening.

\begin{lemma}[Values of literals]\label{lem:values}
$e(\psi)$ and $\ebar(\psi)$ are complements. When $\Box\psi\in S$,
\[
                 \ebar(\Box\psi)=\bdia\,\ebar(\psi).
\]
\end{lemma}
\begin{proof}
Their intersection consists of the unrealisable trees. For the join, suppose
$N_u$ contains both sets. If $u[X]$ were realised, its hole would be witnessed
at a world satisfying either $\psi^+$ or $\psi^-$. Substituting the true literal
at that world makes the same context accept a member of one of the two sets.
Thus $N_u$ is all of $1$, which proves the complement claim.

For one inclusion, each $X\in\ebar(\psi)$ entails $\psi^-$. Hence $\Diamond X$
entails $(\Box\psi)^-$, and all these generators lie in the closed set
$\ebar(\Box\psi)$. For the converse, $\psi^-\in\ebar(\psi)$ gives
$\Diamond\psi^-\in\bdia\,\ebar(\psi)$. Every $Y\in\ebar(\Box\psi)$ entails
$\Diamond\psi^-$: wherever $Y$ is true the box is false, so a successor
falsifies $\psi$. Closure under strengthening gives $Y\in\bdia\,\ebar(\psi)$.
\end{proof}

Lin and Ma~\cite{LM} also use a lattice of closed sets to obtain a finite
model. Here conjunction in the tree language gives the distributivity of $L$,
and we take its nonzero join-prime elements as worlds. Thus $p\le A\vee B$ implies
$p\le A$ or $p\le B$. Put
\[
 pR'q\quad\Longleftrightarrow\quad p\le\bdia q,\qquad
 p\models p_i\quad\Longleftrightarrow\quad p\le e(p_i)\quad(p_i\in S),
\]
and take all other atoms false. Every element $A$ of a finite distributive lattice
is the join of the join-primes below it~\cite{DP}. Indeed, splitting reducible
elements terminates by finiteness, and distributivity makes each nonzero
join-irreducible prime. Since $\bdia$ preserves this join, we obtain the witness rule
\begin{equation}\label{eq:witness}
 p\le\bdia A\quad\Longleftrightarrow\quad
 \exists q\ (pR'q\ \land\ q\le A).
\end{equation}
The reverse implication uses monotonicity.

\begin{lemma}[Truth lemma]
In this model, $p\models\psi$ iff $p\le e(\psi)$ for every $\psi\in S$.
\end{lemma}
\begin{proof}
By Lemma~\ref{lem:values}, primality and $p\ne0$, exactly one of
$p\le e(\psi)$ and $p\le\ebar(\psi)$ holds. Induct on $\psi$.
Atoms have the indicated valuation and $e(\bot)=0$. For implication, the
semantics of entailment gives
\[
 \ebar(\alpha),\, e(\beta)\ \le e(\alpha\to\beta),\qquad
 e(\alpha\to\beta)\cap e(\alpha)\ \le e(\beta).
\]
If $p$ satisfies the implication, induction puts $p$ below $\ebar(\alpha)$
or $e(\beta)$, hence below $e(\alpha\to\beta)$. Conversely, if $p$ lies
below both $e(\alpha\to\beta)$ and $e(\alpha)$ it lies below $e(\beta)$.
For a box the full equivalence is
\[
\begin{aligned}
 p\not\le e(\Box\psi)
 &\iff p\le\ebar(\Box\psi)
  \iff p\le\bdia\,\ebar(\psi)\\
 &\iff \exists q\ (pR'q\ \land\ q\le\ebar(\psi))
  \iff \exists q\ (pR'q\ \land\ q\not\models\psi).
\end{aligned}
\]
Here we used Lemma~\ref{lem:values}, the witness rule and the induction
hypothesis at $q$. The last condition is precisely failure of the box.
\end{proof}

Since $\varphi^+$ is realisable, it belongs to $e(\varphi)$ and lies outside
$0$. Some join-prime therefore lies below $e(\varphi)$, and the truth lemma
makes $\varphi$ true there. It remains to check the frame conditions.

\begin{lemma}[Transfer of a path condition]\label{lem:transfer}
If $(n,I,J)$ holds on the frames of $\K$, then for each $A\in L$,
\[
 \bdia^n A\ \le\ B,\qquad
 B=\bigvee_{i\in I}\bdia^i A\ \vee\ \bigvee_{j\in J}\bdia^j1 .
\]
\end{lemma}
\begin{proof}
By~\eqref{eq:iter} it suffices to show $\Diamond^n X\in B$ for $X\in A$.
Suppose some context $u$ rejecting all of $B$ accepts $\Diamond^n X$.
At the world $v$ witnessing its hole there is an $n$-edge path to a world
satisfying $X$. If the condition gives an $i$-edge path to that same world,
$v$ satisfies $\Diamond^i X$. By~\eqref{eq:iter} this tree belongs to
$\bdia^i A\subseteq B$. If instead a $j$-edge path leads to any world $z$,
choose the sign of $\varphi$ true at $z$. This gives a literal $a\in1$ with
$v$ satisfying $\Diamond^j a$, a member of $\bdia^j1\subseteq B$.
In either case substitution at $v$ makes $u$ accept a member of $B$.
\end{proof}

\begin{proof}[Proof of Theorem~\ref{thm:criterion}]
A path $p(R')^n q$ gives $p\le\bdia^n q$ by induction and monotonicity.
Conversely, from $p\le\bdia^k A$ we can reach some world $r\le A$ in exactly
$k$ edges: take $r=p$ for $k=0$, and otherwise apply~\eqref{eq:witness}
with $\bdia^{k-1}A$ and continue from the chosen successor.
Now apply Lemma~\ref{lem:transfer} at $A=q$. Primality gives either
$p\le\bdia^j1$ for some $j\in J$, which supplies a path of length $j$,
or $p\le\bdia^i q$ for some $i\in I$. If both index sets are empty the
inequality would give $p\le0$, so no premise path exists. In the endpoint
case $i\ge1$. Use $i-1$ steps to reach $r\le\bdia q$, then take the
edge $rR'q$. This last edge reaches exactly the prescribed $q$. For $i=0$
the inequality $p\le q$ alone would leave open whether $p=q$.
The resulting finite frame therefore satisfies every required condition and
carries the world realising $\varphi$.
\end{proof}

\section{Applications to shortening axioms}\label{sec:applications}

\begin{theorem}[Shortening with prescribed length]\label{thm:sets}
Every class of frames defined by a set, finite or infinite, of conditions
$R^n\subseteq R^m$ with $0<m<n$ has the FMP.
\end{theorem}
\begin{proof}
For the empty set of conditions take $D=1$. Otherwise choose a condition
$R^{m_0+D}\subseteq R^{m_0}$ with $m_0$ least. Appending edges gives
$R^{l+D}\subseteq R^l$ for every $l\ge m_0$. For any condition
$R^n\subseteq R^m$ in the set we have $n>m\ge m_0$, so iteration gives
$R^{n+tD}\subseteq R^n\subseteq R^m$ for all $t\ge0$. This is stability
modulo $D$, and every prescribed witness length $m$ is positive.
Theorem~\ref{thm:criterion} applies.
\end{proof}

\begin{proposition}[Finite basis]\label{prop:basis}
Every set of conditions $R^n\subseteq R^m$ with $0\le m<n$ has a finite subset
defining the same class of frames.
\end{proposition}
\begin{proof}
The empty family is its own finite basis. For a nonempty family, write its
conditions as $R^{a+d}\subseteq R^a$.
Choose one with $a$ least, and denote its difference by $D$. It permits
shortening by $D$ at any length at least $a+D$. For each residue $r$ modulo
$D$ that occurs among the differences, choose a condition
$R^{a_r+d_r}\subseteq R^{a_r}$ with $a_r$ least in its residue class.
Finally, for each occurring difference $d<\max_r d_r$, choose a condition
with that difference and least target length. These finitely many choices
suffice. Indeed, consider any required inclusion $R^{m+d}\subseteq R^m$,
and let $r$ be the residue of $d$. If $d\ge d_r$, shorten by $D$ repeatedly
to reach length $m+d_r$, then shorten to $m$ using $m\ge a_r$.
If $d<d_r$, the last group of choices contains a condition with difference
$d$ and target length at most $m$. Appending edges gives the desired inclusion.
\end{proof}

By Sahlqvist completeness~\cite{Sa}, the logic of each family in
Theorem~\ref{thm:sets} is axiomatized by a finite subfamily. For each fixed
logic, its finite basis allows proofs and finite countermodels to be
enumerated in parallel, giving a decision procedure even when the original
axiom set is not recursively enumerable. The resulting decision procedure
is relative to the choice of finite basis.

The finite-basis argument also applies to the converse inclusions
$R^m\subseteq R^n$ with $m<n$. Appending edges shifts a lengthening
condition to any larger starting length, and successive lengthenings
add their differences. Thus each family in Knudstorp's FMP
theorem~\cite[Theorem~2.8]{Kn} has a finite subfamily axiomatizing
the same logic. His decidability corollary for finite
families~\cite[Corollary~2.9]{Kn} therefore applies to each of these logics.

\begin{theorem}[Shortening along arithmetic progressions]\label{thm:prog}
Consider any set of conditions of the form
\[
 R^{a+kg}\subseteq \bigcup_{j=0}^{k-1} R^{a+jg},\qquad a,g,k\ge1.
\]
If the step sizes $g$ have a common positive multiple, the class of frames
satisfying all the conditions has the FMP.
\end{theorem}
\begin{proof}
Choose a common positive multiple $D$. On a frame satisfying the set,
fix one condition and write $n=a+kg$. A path of length $n+tD$ has length
congruent to $a$ modulo $g$. While at least $n$ edges remain, replace the
last $n$ by a permitted shortcut. Each replacement preserves the endpoints
and decreases the length by a positive multiple of $g$, leaving at least
$a$ edges. Thus the final length lies between $a$ and $n-1$ and is
congruent to $a$ modulo $g$. This proves stability modulo $D$ for every
condition in the set. All prescribed lengths are positive, so
Theorem~\ref{thm:criterion} applies.
\end{proof}

\begin{proposition}[Finite basis for progression conditions]\label{prop:progbasis}
Every family in Theorem~\ref{thm:prog} whose step sizes have a common
positive multiple has a finite subset defining the same class of frames.
\end{proposition}
\begin{proof}
Write $C(a,g,k)$ for the displayed condition in Theorem~\ref{thm:prog}.
Fix $g$ and suppose $a'\ge a$ and $k'\ge k$. In a path of length
$n'=a'+k'g$, apply $C(a,g,k)$ to the first $a+kg$ edges and retain the
rest. The resulting path has the same endpoints and length $n'-ig$ for
some $1\le i\le k$. Since $0\le k'-i<k'$, this is one of the lengths
allowed by $C(a',g,k')$. Only divisors of the common multiple occur as
step sizes. For each such $g$, Dickson's lemma gives finitely many minimal
pairs $(a,k)$ in the componentwise order among those occurring in the
family. Each pair dominates a minimal pair, so the conditions indexed by
these minima suffice.
\end{proof}

Every finite progression family admits a common multiple, as does any
family with consecutive shortcut lengths ($g=1$). By Sahlqvist completeness,
Proposition~\ref{prop:progbasis} gives a finite axiomatization for each
logic covered by Theorem~\ref{thm:prog}. Its FMP then gives decidability.

One may also impose both a prescribed-length family from
Theorem~\ref{thm:sets} and a progression family from Theorem~\ref{thm:prog}
with a common multiple of its step sizes. On frames satisfying both
families, each condition is stable modulo the least common multiple of the
two periods, since every multiple of a period is again a period.
Theorem~\ref{thm:criterion} gives the FMP for the combined family.
The union of the two finite bases axiomatizes its logic, so it too is decidable.

\begin{corollary}[Shortening to a positive length]\label{thm:mtrans}
For each $m\ge1$, the class of frames satisfying
$R^{m+1}\subseteq R\cup\cdots\cup R^m$ has the FMP.
\end{corollary}
\begin{proof}
Take $a=g=1$ and $k=m$ in Theorem~\ref{thm:prog}.
\end{proof}

In Dvorkin's notation~\cite{Dv}, the corresponding axiom is
$\Trans_m:=\Diamond^{m+1}p\to\bigvee_{i=1}^{m}\Diamond^ip$.
By Sahlqvist completeness, $\mathbf K+\Trans_m$ has the FMP and is
decidable. For $m=1$ this is $\mathbf{K4}$. The disjunction in
$\wTrans_m$ starts at $i=0$, permitting a shortcut of length zero.
This leaves the weak case of Dvorkin's question open for $m\ge2$.

In fact, a nonempty family of positive-length $m$-transitivity axioms is
equivalent to the axiom for its least $m$. On a frame satisfying that axiom,
any path longer than $m$ can be shortened repeatedly to a positive length
at most $m$, with the same endpoints.

\begin{corollary}\label{cor:single}
For all $m,n\ge0$, the logic $\mathbf K\oplus(\Box^m p\to\Box^n p)$ has the
finite model property and is decidable.
\end{corollary}
\begin{proof}
For $m=n$ the axiom is a tautology. For $0<m<n$ apply
Theorem~\ref{thm:sets}. Knudstorp~\cite{Kn} gives $m>n>1$, and
Gabbay~\cite{Ga} gives $m>n=1$. It remains to consider exponent zero.

For $k>0$, the axiom $\Box^k p\to p$ corresponds to $R^0\subseteq R^k$.
Theorem~\ref{thm:criterion} applies with $(n,I,J)=(0,\{k\},\varnothing)$:
the zero-length premise makes stability automatic, and $k$ is positive.
The converse axiom $p\to\Box^k p$ corresponds to $R^k\subseteq R^0$ and also
has the FMP. Indeed, any $k$-step path from a given world returns to
that world. On such a closed walk each vertex $x$ has only its designated
successor $y$: follow the walk from $y$ for $k-1$ steps to $x$ and take any
edge out of $x$. Its endpoint must be $y$. The generated frame is therefore a
cycle of at most $k$ worlds. If there is no $k$-step path from the given world,
its unravelling has depth less than $k$. At each retained node choose one
successor witnessing each false boxed subformula of the formula under
consideration. This gives a finite subtree, preserves subformula truth by
induction, and leaves $R^k$ empty.

Each logic is complete for its frame class by Sahlqvist's theorem.
Finite axiomatizability and the FMP give decidability.
\end{proof}

\paragraph{Limits of the criterion.}
Consider the condition $R^4\subseteq R\cup R^3$. Take the directed triangle
$a\to b\to c\to a$, add a loop at $c$, and add a fourth world $s$ with the
single edge $s\to a$. Every four-edge walk using the loop shortens to three
edges by deleting one traversal. Every other four-edge walk contains the
whole triangle and shortens to one edge. The frame thus satisfies the
condition. From $s$, however, the only one-edge walk ends at $a$ and the
only three-edge walk ends at $c$. The walk $s\to a\to b\to c\to a\to b$
can be extended at $c$ to every length at least five. For every $D\ge1$
there is therefore a walk of length $4+D$ from $s$ to $b$ with neither
permitted shortcut. This rules out every period for the stated condition.
The argument leaves open whether this frame class has the FMP.

\section*{Formal verification and availability}
The Lean~4 formalisation is archived on
\href{https://doi.org/10.5281/zenodo.24874800}{Zenodo (doi:10.5281/zenodo.24874800)}.
Theorem~\ref{thm:criterion} is \texttt{FMP.fmp\_criterion} in \texttt{FMP/Main.lean}.
The archive also verifies the frame theorems for prescribed lengths,
arithmetic progressions and positive-length $m$-transitivity, together with
Proposition~\ref{prop:basis}. The passage to modal logics uses Sahlqvist completeness.
Proposition~\ref{prop:progbasis} and the combined-family consequence have paper
proofs here. The archived counterexample to stability uses five worlds.

With \texttt{elan} installed, run the following in the extracted project directory:
\begin{verbatim}
lake exe cache get
lake build
lake env lean Verify.lean
\end{verbatim}
The last command lists the axiom dependencies. The archive's \texttt{README.md}
gives instructions for fresh kernel checks.

\section*{AI assistance}
Under the author's direction, Anthropic's Claude models found the proof and
formalised the frame theorems in Lean. Both Anthropic's and OpenAI's models
helped prepare and revise the exposition.

The project transcripts date the first proof to 11 days and 18 hours after the
search began. For the project as a whole, including verification and writing,
the 577 transcripts contain approximately 15,900 model responses.

\begingroup
\footnotesize
\newcommand{\bibfitem}[7]{\bibitem{#1}}
\let\bibritem\bibfitem
\newcommand{\guysmagic}[1]{#1,}
\newcommand{\yearmagic}[2]{#1 #2}
\newcommand{\TheSortKeyIs}[1]{}
\newcommand{\weaktie}{\nobreakspace}
\newcommand{\biband}{\textnormal{and}}
\newcommand{\jslname}{\textbf{\textit{The Journal of Symbolic Logic}}}
\bibliographystyle{asl}
\bibliography{finite-model-property-for-path-shortening-modal-reduction-principles}
\endgroup

\end{document}